\documentclass[11pt,a4paper]{article}

\usepackage[margin=1in,headheight=14pt]{geometry}
\usepackage{amsmath,amssymb,amsthm,mathtools}
\usepackage{booktabs}
\usepackage{array}
\usepackage{graphicx}
\usepackage{enumitem}
\usepackage{microtype}
\usepackage{fancyhdr}
\usepackage[hidelinks]{hyperref}

\makeatletter
\def\@fnsymbol#1{\ensuremath{\ifcase#1\or *\or \dagger\or \ddagger\or
   \mathsection\or \mathparagraph\or \|\or **\or \dagger\dagger
   \or \ddagger\ddagger \else\@ctrerr\fi}}
\makeatother

\fancypagestyle{plain}{
  \fancyhf{}
  \fancyfoot[C]{\thepage}

}

\theoremstyle{plain}
\newtheorem{theorem}{Theorem}[section]
\newtheorem{proposition}[theorem]{Proposition}
\newtheorem{lemma}[theorem]{Lemma}

\theoremstyle{definition}
\newtheorem{definition}[theorem]{Definition}

\theoremstyle{remark}
\newtheorem{remark}[theorem]{Remark}

\newcommand{\CB}{C_B}
\newcommand{\Tcal}{\mathcal{T}}
\newcommand{\Ucal}{\mathcal{U}}
\newcommand{\Bcal}{\mathcal{B}}
\newcommand{\Nbb}{\mathbb{N}}

\newcommand{\Qbb}{\mathbb{Q}}
\DeclareMathOperator{\dist}{dist}

\begin{document}
\thispagestyle{plain}

\begin{center}
  \rule{\linewidth}{1.6pt}\\[0.55cm]
  {\LARGE\scshape A Cyclomatic Phase Transition for Degree--Betweenness\\[0.2cm]
  Rank Inversion in Connected Graphs\par}
  \vspace{0.45cm}
  \rule{\linewidth}{1.6pt}\\[0.45cm]
  {\normalsize\scshape A Preprint}\\[0.65cm]
  {\large\bfseries Mostafa Mohamed Samy Mostafa}\\[0.15cm]
  Cairo University, Cairo, Egypt\\[0.1cm]
  \texttt{mostafa\_m\_samy@stud.cu.edu.eg}\\[0.08cm]
  ORCID: \href{https://orcid.org/0009-0004-4026-0349}{\texttt{0009-0004-4026-0349}}
\end{center}
\vspace{0.3cm}

\begin{abstract}
We investigate the extremal ordinal relationship between vertex degree $d(v)$ and geodesic betweenness centrality $\CB(v)$ in finite, simple, connected, unweighted graphs, measured via the Goodman--Kruskal rank correlation $\gamma(G)$, Kendall's $\tau_b(G)$, and Spearman's $\rho(G)$. We establish a sharp topological phase transition governed by the cyclomatic number $\nu(G) = |E(G)| - |V(G)| + 1$:
\begin{enumerate}[label=(\roman*),nosep,leftmargin=2em]
    \item \emph{Universal positivity for $\nu \in \{0,1\}$:} Every tree on $n \ge 3$ vertices and every non-regular connected unicyclic graph on $n \ge 4$ vertices satisfies $C(G) - D(G) > 0$, forcing $\gamma(G) > 0$ and $\tau_b(G) > 0$ unconditionally.
    \item \emph{Exact asymptotic constant on trees ($\nu=0$):} Over the class $\Tcal_n$ of $n$-vertex trees, we prove $\gamma(T) > \frac{\sqrt{2}}{\sqrt{n} + \sqrt{2}}$ for every $T \in \Tcal_n$ ($n \ge 3$), and construct an explicit double-caterpillar-on-a-path family $DC(m,p)$ attaining this bound asymptotically, establishing the exact limit
    \[
        \lim_{n \to \infty} \sqrt{n}\,\min_{T \in \Tcal_n} \gamma(T) = \sqrt{2}.
    \]
    \item \emph{Scaling jump on unicyclic graphs ($\nu=1$):} Over the class $\Ucal_n^{\mathrm{nr}}$ of non-regular connected $n$-vertex unicyclic graphs, the extremal floor drops to $\Theta(n^{-1})$: we prove $\gamma(G) \ge \frac{1}{2n-3}$ universally, while the triangle--cherry family $U_n^* = C_3 - P_{n-5} - K_{1,2}$ attains $\gamma(U_n^*) = \frac{2}{n-4}$ for all $n \ge 8$.
    \item \emph{Sign flip at $\nu=2$ and global minimality:} Negative rank correlation becomes achievable immediately for bicyclic graphs. The triangle dumbbell $D_n = C_3 - P_{n-5} - C_3$ satisfies $\gamma(D_n) = \frac{10-n}{n-2}$ for all $n \ge 7$, turning strictly negative at $n=11$ and converging to $-1$ as $n \to \infty$. Exact rational enumeration of all $3{,}803$ non-isomorphic bicyclic graphs with $n \le 10$ proves that $n=11$ is the exact minimum order for negative degree--betweenness correlation among bicyclic graphs, with $D_{10}$ uniquely attaining $\gamma = \tau_b = \rho = 0$ at $n=10$.
    \item \emph{Exact total rank reversal:} For every integer $k \ge 3$, we construct an explicit symmetric hourglass clique-join graph $H(n_0,\dots,n_{k-1})$ having $k$ distinct degree classes whose degree and betweenness rankings are exact reverses of one another, achieving $\gamma = \tau_b = \rho = -1$ simultaneously.
\end{enumerate}
As a complementary local result, we prove a parity obstruction showing that no tree of even order can possess a unique maximum-betweenness vertex of degree~$2$, whereas at $n=9$ there exists a unique tree exhibiting strict hub--broker inversion.
\end{abstract}

\noindent\textbf{Keywords:} Geodesic betweenness centrality; Degree--betweenness rank correlation; Goodman--Kruskal gamma; Cyclomatic number; Extremal graph theory; Trees; Unicyclic graphs; Bicyclic graphs.

\section{Introduction and Main Results}

Centrality indices quantify the structural prominence of vertices in a connected graph from complementary geometric and combinatorial perspectives~\cite{Bavelas1948,Sabidussi1966,Freeman1979,WassermanFaust1994,Newman2010}. Among these invariants, vertex degree $d(v)$ and geodesic betweenness centrality $\CB(v)$---independently introduced by Anthonisse~\cite{Anthonisse1971} and Freeman~\cite{Freeman1977}, and computed in $O(nm)$ time via Brandes' algorithm~\cite{Brandes2001}---represent the two canonical extremes of locality and globality. Whereas degree counts only immediate adjacencies, betweenness aggregates the fraction of shortest paths traversing a vertex across the entire metric space of the graph~\cite{Borgatti2005,BorgattiEverett2006,Opsahl2010}. Classical graph-theoretic investigations of metric centers date back to Jordan's theorem on tree centers~\cite{Jordan1869} and distance-sum invariants~\cite{Entringer1976}, and remain central in modern structural and extremal graph theory~\cite{Harary1969,Bollobas1978,West2001,BondyMurty2008,Diestel2017}.

In complex-network analysis, empirical and statistical studies have long observed that degree and betweenness are typically positively correlated in scale-free, small-world, and modular topologies~\cite{WattsStrogatz1998,AlbertBarabasi2002,Goh2001,Holme2002,Barthelemy2004,Newman2005}, yet notable discrepancies arise around low-degree inter-community bridges and high-degree local cliques~\cite{Guimera2005,Kitsak2010,BoldiVigna2014,Schoch2016}. From a purely combinatorial standpoint, prior theoretical work has examined exact betweenness formulas on trees and sparse graphs~\cite{ComellasGago2007,Gago2012}, spectral and perturbation properties of centrality rankings~\cite{Bonacich1987,EverettBorgatti2005}, and the localization of betweenness centers~\cite{MadarasParalic2026}. However, a fundamental extremal question regarding the \emph{global ordinal agreement} between degree and betweenness has remained uncharacterized:
\begin{quote}
\emph{Given a connected simple graph $G$ of order $n$ and cyclomatic number $\nu(G) = |E(G)| - |V(G)| + 1$, how strongly can the vertex rankings induced by $d(v)$ and $\CB(v)$ disagree, and when can global rank inversion occur?}
\end{quote}

Because sparse and symmetric graphs frequently exhibit ties in both degree and betweenness (for instance, all leaves in a tree share $d=1$ and $\CB=0$), any rigorous extremal analysis of ordinal disagreement must account explicitly for tied pairs. Following classical nonparametric rank-association theory~\cite{Spearman1904,Kendall1938,Kendall1945,Kendall1948,GoodmanKruskal1954,Agresti2010}, we analyze the Goodman--Kruskal rank correlation $\gamma(G) = \frac{C(G) - D(G)}{C(G) + D(G)}$, alongside Kendall's tie-adjusted $\tau_b(G)$ and Spearman's mid-rank correlation $\rho(G)$.

Our central finding is that the cyclomatic number $\nu(G)$ governs a sharp four-regime phase transition in degree--betweenness rank inversion, summarized in Table~\ref{tab:summary}.

\begin{table}[ht]
\centering
\caption{Cyclomatic phase transition for degree--betweenness rank correlation in connected simple graphs of order $n$.}
\label{tab:summary}
\footnotesize
\setlength{\tabcolsep}{4.5pt}
\begin{tabular}{@{}lcccc@{}}
\toprule
Graph class & $\nu(G)$ & Sign of $\gamma,\tau_b$ & Scaling of $\min \gamma(G)$ & Canonical witness \\
\midrule
Trees ($\Tcal_n$, $n \ge 3$) & $0$ & Strictly $>0$ & $\sqrt{2}\,n^{-1/2} + O(n^{-1})$ & $DC(m,p)$ \\
Unicyclic ($\Ucal_n^{\mathrm{nr}}$, $n \ge 4$) & $1$ & Strictly $>0$ & $\bigl[\frac{1}{2n-3},\,\frac{2}{n-4}\bigr]$ & $U_n^* = C_3 - P_{n-5} - K_{1,2}$ \\
Bicyclic ($\Bcal_n$, $n \ge 11$) & $2$ & $<0$ achievable & $-1 + O(n^{-1})$ & $D_n = C_3 - P_{n-5} - C_3$ \\
General ($k \ge 3$ degs.) & $\ge 54$ & Exact $-1$ & $\gamma = \tau_b = \rho = -1$ & $H(n_0,\dots,n_{k-1})$ \\
\bottomrule
\end{tabular}
\end{table}

Throughout, all graphs are finite, simple, connected, and unweighted, with $n = |V(G)|$ vertices and $m = |E(G)|$ edges. Let $\Tcal_n$, $\Ucal_n^{\mathrm{nr}}$, and $\Bcal_n$ denote the classes of $n$-vertex trees, non-regular connected $n$-vertex unicyclic graphs, and non-regular connected $n$-vertex bicyclic graphs, respectively.

\begin{theorem}[Universal Positivity for $\nu \in \{0,1\}$]\label{thm:positivity}
Let $G$ be a connected simple graph on $n$ vertices with cyclomatic number $\nu(G) \in \{0,1\}$. If $G$ is a tree with $n \ge 3$, or a non-regular unicyclic graph with $n \ge 4$, then $C(G) - D(G) \ge 1$. Consequently, both $\gamma(G)$ and $\tau_b(G)$ are well-defined and satisfy
\[
    \gamma(G) > 0 \qquad \text{and} \qquad \tau_b(G) > 0.
\]
\end{theorem}

\begin{theorem}[Exact Asymptotic Floor on Trees]\label{thm:trees_asymp}
For every tree $T \in \Tcal_n$ with $n \ge 3$,
\[
    \gamma(T) > \frac{\sqrt{2}}{\sqrt{n} + \sqrt{2}}.
\]
Moreover, for every integer $n \ge 22$, the double-caterpillar-on-a-path tree $DC(m,p)$ with $m = \lfloor \sqrt{n/2}\rfloor$ and $p = n - 4m - 2$ satisfies $\sqrt{n}\,\gamma(DC(m,p)) \to \sqrt{2}$ as $n \to \infty$. Hence
\[
    \lim_{n \to \infty} \sqrt{n}\,\min_{T \in \Tcal_n} \gamma(T) = \sqrt{2}.
\]
\end{theorem}

\begin{theorem}[$\Theta(n^{-1})$ Scaling Jump on Unicyclic Graphs]\label{thm:unicyclic}
For every non-regular connected unicyclic graph $G \in \Ucal_n^{\mathrm{nr}}$ with $n \ge 4$,
\[
    \gamma(G) \ge \frac{1}{2n - 3}.
\]
Conversely, for every $n \ge 8$, the triangle--cherry graph $U_n^* = C_3 - P_{n-5} - K_{1,2}$ belongs to $\Ucal_n^{\mathrm{nr}}$ and attains
\[
    \gamma(U_n^*) = \frac{2}{n - 4}.
\]
In particular, $\min_{G \in \Ucal_n^{\mathrm{nr}}} \gamma(G) = \Theta(n^{-1})$.
\end{theorem}

\begin{theorem}[Bicyclic Sign Flip and Minimum Order]\label{thm:bicyclic}
For every integer $n \ge 7$, the bicyclic triangle dumbbell $D_n = C_3 - P_{n-5} - C_3$ satisfies
\[
    C(D_n) = 8, \qquad D(D_n) = 2(n - 6), \qquad \gamma(D_n) = \frac{10 - n}{n - 2}.
\]
Thus $\gamma(D_{10}) = \tau_b(D_{10}) = \rho(D_{10}) = 0$, $\gamma(D_{11}) = -\frac{1}{9} < 0$, and $\lim_{n \to \infty} \gamma(D_n) = -1$. Furthermore, by exact rational verification over all $3{,}803$ non-isomorphic connected bicyclic graphs of order $4 \le n \le 10$, every non-regular bicyclic graph with $n \le 9$ satisfies $\gamma(G) > 0$, $D_{10}$ is the unique bicyclic graph of order $10$ with $\gamma(G) = 0$, and $n = 11$ is the exact minimum order of a bicyclic graph with negative degree--betweenness rank correlation.
\end{theorem}

\begin{theorem}[Exact Total Rank Reversal for Arbitrary Degree Diversity]\label{thm:hourglass}
For every integer $k \ge 3$, there exists a connected simple graph $G$ whose vertices realize exactly $k$ distinct degrees such that the degree partition and the betweenness partition coincide in exact reverse order; in particular,
\[
    \gamma(G) = \tau_b(G) = \rho(G) = -1.
\]
Specifically, for $r = k - 1 \ge 2$, the symmetric hourglass clique-join $H(3^r, 3^{r-1}, \dots, 3, 1)$ on $3^{r+1} - 2$ vertices satisfies this property. For $k = 3$, the smallest hourglass clique-join attaining $\gamma = \tau_b = \rho = -1$ is $H(6,3,1)$ on $19$ vertices.
\end{theorem}

Finally, complementing these global correlation bounds, we establish a sharp local parity obstruction for trees.

\begin{proposition}[Parity Obstruction for Local Hub--Broker Inversion in Trees]\label{prop:parity}
No tree of even order $n = 2m$ possesses a unique maximum-betweenness vertex of degree~$2$. For odd $n$, the smallest order admitting a tree with a unique maximum-degree vertex $h$, a unique maximum-betweenness vertex $b \neq h$, and $d(b) = 2$ is $n = 9$, attained by a unique non-isomorphic tree $T_9^*$.
\end{proposition}

\section{Preliminaries and Local Obstructions}\label{sec:prelim}

\subsection{Betweenness Centrality and Tie-Aware Rank Correlations}

Let $G = (V,E)$ be a finite, simple, connected, unweighted graph on $n = |V|$ vertices and $m = |E|$ edges, with cyclomatic number $\nu(G) = m - n + 1 \ge 0$~\cite{Berge1973,Diestel2017}. For $s,t \in V$, let $\sigma_{st}$ denote the number of shortest $s$--$t$ paths in $G$, and for $v \in V \setminus \{s,t\}$, let $\sigma_{st}(v)$ denote the number of shortest $s$--$t$ paths passing through $v$. The \emph{unnormalized geodesic betweenness centrality} of $v$ (over unordered vertex pairs) is~\cite{Freeman1977,Brandes2001}
\[
    \CB(v) = \sum_{\substack{\{s,t\} \subseteq V \setminus \{v\}}} \frac{\sigma_{st}(v)}{\sigma_{st}} \in \Qbb_{\ge 0}.
\]
On a tree $T \in \Tcal_n$, every pair of vertices is joined by a unique path. If deleting $v$ decomposes $T - v$ into connected components of orders $s_1, \dots, s_{d(v)}$ (summing to $n-1$), then~\cite{ComellasGago2007,Gago2012}
\begin{equation}\label{eq:tree_cb}
    \CB(v) = \sum_{1 \le i < j \le d(v)} s_i s_j = \frac{(n-1)^2 - \sum_{i=1}^{d(v)} s_i^2}{2} \in \Nbb_0.
\end{equation}
In particular, if $d(v) = 2$ and $T - v$ has components of sizes $s$ and $n - 1 - s$, then $\CB(v) = s(n - 1 - s)$.

To compare the vertex rankings induced by $d : V \to \Nbb$ and $\CB : V \to \Qbb_{\ge 0}$, partition the $\binom{n}{2}$ unordered vertex pairs $\{u,v\} \subseteq V$ into five disjoint sets:
\begin{align*}
    \mathcal{C} &= \bigl\{\{u,v\} : (d(u)-d(v))(\CB(u)-\CB(v)) > 0\bigr\} && \text{(concordant pairs, } C = |\mathcal{C}|\text{)},\\
    \mathcal{D} &= \bigl\{\{u,v\} : (d(u)-d(v))(\CB(u)-\CB(v)) < 0\bigr\} && \text{(discordant pairs, } D = |\mathcal{D}|\text{)},
\end{align*}
together with pairs tied in degree only ($T_d$), tied in betweenness only ($T_B$), and tied in both ($T_{dB}$). Note that $C + D + T_d + T_B + T_{dB} = \binom{n}{2}$.

\begin{definition}[Rank Correlation Invariants]
Whenever $C + D > 0$, the \emph{Goodman--Kruskal rank correlation}~\cite{GoodmanKruskal1954,Agresti2010} between degree and betweenness is
\[
    \gamma(G) = \frac{C - D}{C + D} \in [-1, 1].
\]
Whenever neither $d$ nor $\CB$ is constant on $V$, \emph{Kendall's tie-adjusted correlation}~\cite{Kendall1945,Kendall1948} is
\[
    \tau_b(G) = \frac{C - D}{\sqrt{\bigl(\binom{n}{2} - T_d - T_{dB}\bigr)\bigl(\binom{n}{2} - T_B - T_{dB}\bigr)}} \in [-1, 1],
\]
and \emph{Spearman's correlation} $\rho(G) \in [-1,1]$~\cite{Spearman1904} is the Pearson correlation of the mid-rank vectors of $d$ and $\CB$.
\end{definition}

Note two immediate consequences: (i) $\gamma(G)$ and $\tau_b(G)$ always share the exact sign of $C - D$, with $|\tau_b(G)| \le |\gamma(G)|$; and (ii) $\gamma(G) = -1$ occurs if and only if $C = 0 < D$, whereas $\gamma(G) = \tau_b(G) = \rho(G) = -1$ occurs if and only if $d$ and $\CB$ induce the \emph{exact same partition} of $V$ into tie classes, ordered oppositely.

\subsection{The Simplicial Obstruction and Even-Order Tree Parity}

Recall that a vertex $v \in V(G)$ is \emph{simplicial} if its open neighborhood $N(v)$ induces a clique~\cite{Dirac1961}. It is a classical observation~\cite{ComellasGago2007} that $\CB(v) = 0$ if and only if $v$ is simplicial. An immediate consequence is that in any connected unweighted graph $G$, no vertex of maximum degree $\Delta(G)$ can have zero betweenness unless $G \cong K_n$: indeed, if $N(v)$ is a clique and $V(G) \neq N[v]$, connectivity yields some $u \in N(v)$ with a neighbor outside $N[v]$, forcing $d(u) \ge \Delta(G) + 1$, a contradiction. Thus, in unweighted graphs, extreme rank inversion cannot arise from a zero-betweenness hub; it must instead arise from low-degree bridge vertices accumulating higher betweenness than higher-degree local hubs.

In trees, even a purely \emph{local} strict inversion---where a degree-$2$ vertex is the unique betweenness maximizer while a vertex of degree $\ge 3$ is the unique degree maximizer---is subject to an exact parity obstruction.

\begin{figure}[ht]
\centering
\includegraphics[width=\textwidth]{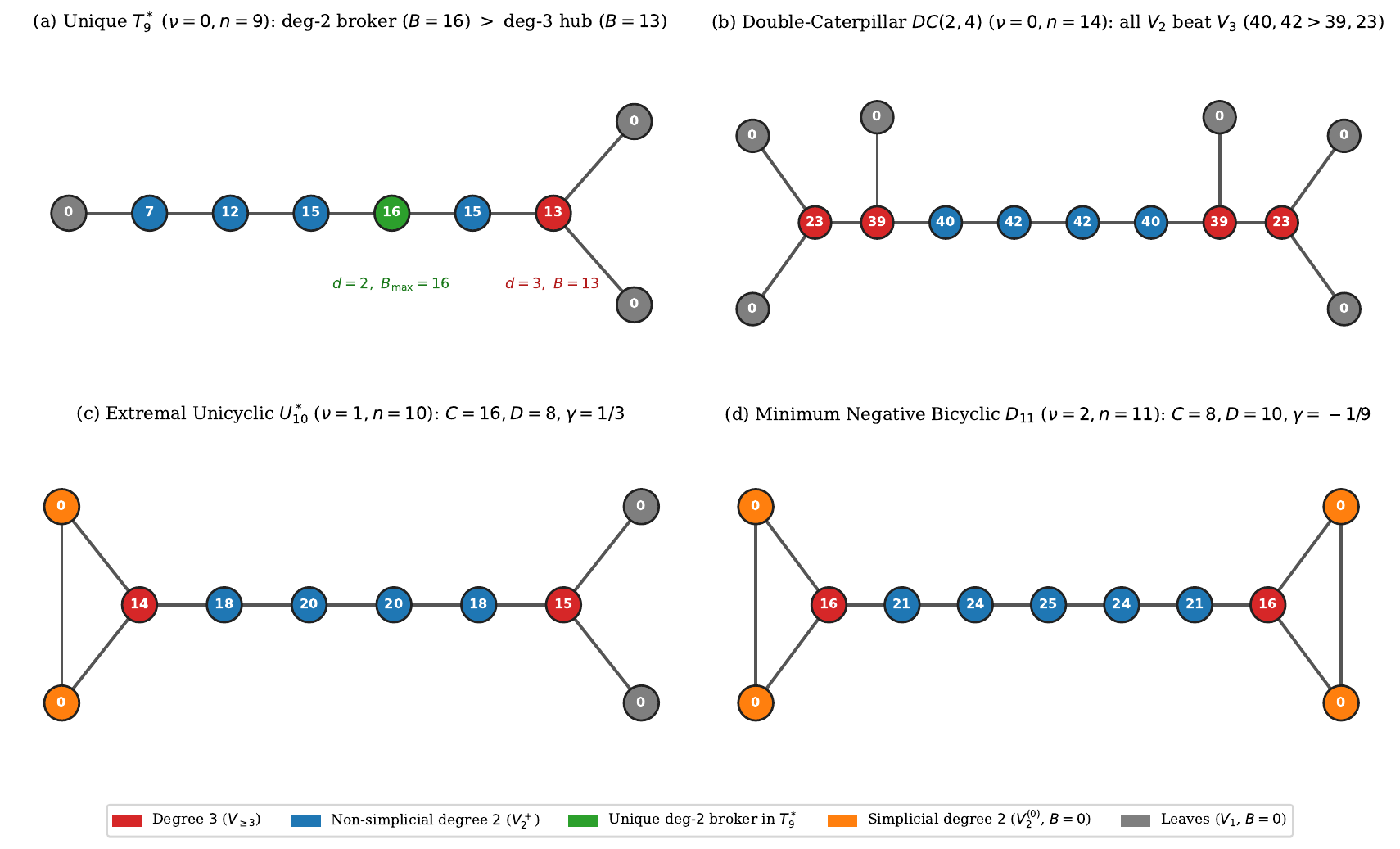}
\caption{Canonical extremal graphs across cyclomatic regimes (vertex labels show exact integer unnormalized betweenness $\CB(v)$): (a) unique minimal local hub--broker inversion tree $T_9^*$; (b) double-caterpillar-on-a-path $DC(2,4)$ where all $V_2$ strictly outrank all $V_3$; (c) extremal unicyclic triangle--cherry $U_{10}^*$; (d) minimum-order negative bicyclic triangle dumbbell $D_{11}$.}
\label{fig:witnesses}
\end{figure}

\begin{proof}[Proof of Proposition~\ref{prop:parity}]
Suppose $T$ is a tree of even order $n = 2m \ge 4$ and let $u \in V(T)$ have $d(u) = 2$. Let $T_1, T_2$ be the two components of $T - u$, with sizes $s = |V(T_1)|$ and $2m - 1 - s = |V(T_2)|$. Without loss of generality, assume $s \le m - 1$ (since $s + (2m-1-s) = 2m-1$ is odd, equality $s = 2m-1-s$ is impossible).

Let $v$ be the unique neighbor of $u$ in $T_2$. Deleting $v$ from $T$ produces one component $T_1 \cup \{u\}$ of size $s + 1$, together with $d(v) - 1$ remaining components of sizes $c_1, \dots, c_{d(v)-1} \ge 1$ satisfying $\sum_{i=1}^{d(v)-1} c_i = |V(T_2)| - 1 = 2m - 2 - s$. By~\eqref{eq:tree_cb},
\begin{align*}
    \CB(v) &= (s + 1)(2m - 2 - s) + \sum_{1 \le i < j \le d(v)-1} c_i c_j,\\
    \CB(u) &= s(2m - 1 - s).
\end{align*}
Subtracting yields
\[
    \CB(v) - \CB(u) = 2(m - 1 - s) + \sum_{1 \le i < j \le d(v)-1} c_i c_j \ge 0.
\]
If $s < m - 1$, then $2(m - 1 - s) \ge 2$, so $\CB(v) > \CB(u)$. If $s = m - 1$ and $d(v) \ge 3$, then the sum over $1 \le i < j \le d(v)-1$ is at least $1$, so again $\CB(v) > \CB(u)$. Finally, if $s = m - 1$ and $d(v) = 2$, then $\CB(v) = \CB(u)$, so $u$ cannot be the \emph{unique} maximum-betweenness vertex of $T$.

For odd $n$, exhaustive enumeration of all non-isomorphic trees on $n \le 9$ vertices~\cite{Otter1948} (Table~\ref{tab:tree_census}) shows zero qualifying trees for $n \le 8$ and a unique qualifying tree $T_9^*$ at $n = 9$, formed by attaching two pendant leaves to one endpoint of a $7$-vertex path $P_7$: its unique degree-$3$ vertex $h$ has $\CB(h) = 13$, whereas the degree-$2$ midpoint $b$ at distance~$2$ from $h$ has unique maximum betweenness $\CB(b) = 4 \cdot 4 = 16$ (see Figure~\ref{fig:witnesses}(a)).
\end{proof}

\section{Universal Positivity for \texorpdfstring{$\nu \in \{0, 1\}$}{nu in \{0, 1\}}}\label{sec:positivity}

We now prove Theorem~\ref{thm:positivity} by deriving a general degree-partition identity that isolates the exact algebraic mechanism linking the cyclomatic number $\nu(G)$ to $C(G) - D(G)$.

\begin{lemma}[Excess-Degree Handshaking Identity]\label{lem:handshaking}
Let $G$ be a connected simple graph of order $n$ and cyclomatic number $\nu = m - n + 1$. Partition $V(G)$ into
\[
    V_1 = \{v : d(v) = 1\}, \qquad V_2 = \{v : d(v) = 2\}, \qquad V_{\ge 3} = \{v : d(v) \ge 3\},
\]
with $n_1 = |V_1|$, $n_2 = |V_2|$, and $k = |V_{\ge 3}|$. Let $k_3 = |\{v : d(v)=3\}|$, $k_{\ge 4} = |\{v : d(v) \ge 4\}| = k - k_3$, and define the \emph{excess degree}
\[
    \Delta_{\mathrm{ex}} = \sum_{v \in V_{\ge 3}} (d(v) - 3) \ge k_{\ge 4} \ge 0.
\]
Then
\begin{equation}\label{eq:n1_identity}
    n_1 = k + \Delta_{\mathrm{ex}} + 2(1 - \nu).
\end{equation}
\end{lemma}

\begin{proof}
Since $m = n - 1 + \nu$, the handshaking lemma~\cite{Harary1969,BondyMurty2008} gives
\[
    \sum_{v \in V(G)} (d(v) - 2) = 2m - 2n = 2(\nu - 1).
\]
Expanding the left-hand side over $V_1$, $V_2$, and $V_{\ge 3}$ yields
\[
    -n_1 + \sum_{v \in V_{\ge 3}} \bigl(1 + (d(v) - 3)\bigr) = -n_1 + k + \Delta_{\mathrm{ex}} = 2(\nu - 1),
\]
which rearranges immediately to~\eqref{eq:n1_identity}.
\end{proof}

\begin{proof}[Proof of Theorem~\ref{thm:positivity}]
Let $G$ be a tree ($n \ge 3$, $\nu = 0$) or a non-regular connected unicyclic graph ($n \ge 4$, $\nu = 1$). Split $V_2 = V_2^{(0)} \cup V_2^+$ into simplicial degree-$2$ vertices ($n_2^{(0)} = |V_2^{(0)}|$, having $\CB = 0$) and non-simplicial degree-$2$ vertices ($n_2^+ = |V_2^+|$, having $\CB > 0$). Note that on a tree, $V_2^{(0)} = \emptyset$, while on a unicyclic graph $V_2^{(0)}$ consists precisely of degree-$2$ vertices belonging to a triangle.

Crucially, \emph{no vertex $v \in V_{\ge 3}$ can be simplicial}: if $v \in V_{\ge 3}$ were simplicial, then its closed neighborhood $N[v]$ would contain a copy of $K_4$, forcing $\nu(G) \ge \nu(K_4) = 3 > 1$, a contradiction. Therefore $\CB(v) > 0$ for every $v \in V_{\ge 3}$, while $\CB(v) = 0$ for every $v \in V_1 \cup V_2^{(0)}$.

We now lower-bound $C$ and upper-bound $D$:
\begin{itemize}[leftmargin=1.5em]
    \item \emph{Lower bound on $C$:} Every pair in $(V_1 \times V_2^+) \cup (V_1 \times V_{\ge 3}) \cup (V_2^{(0)} \times V_{\ge 3})$ has strictly smaller degree paired with $\CB = 0$ and strictly larger degree paired with $\CB > 0$. All such pairs are strictly concordant, so
    \begin{equation}\label{eq:C_lb}
        C \ge n_1(n_2^+ + k) + n_2^{(0)} k.
    \end{equation}
    \item \emph{Upper bound on $D$:} Pairs within $V_1 \times V_1$ or $V_2 \times V_2$ are tied in degree, and pairs in $V_1 \times V_2^{(0)}$ are tied at $\CB = 0$. Consequently, discordant pairs can occur only in $V_2^+ \times V_{\ge 3}$ or between vertices of distinct degrees inside $V_{\ge 3}$. Inside $V_{\ge 3}$, pairs of distinct degrees cannot lie within $V_3 \times V_3$, so at most $k_3 k_{\ge 4} + \binom{k_{\ge 4}}{2} = k k_{\ge 4} - \frac{k_{\ge 4}(k_{\ge 4}+1)}{2}$ pairs inside $V_{\ge 3}$ can be discordant. Hence
    \begin{equation}\label{eq:D_ub}
        D \le n_2^+ k + k k_{\ge 4} - \frac{k_{\ge 4}(k_{\ge 4} + 1)}{2}.
    \end{equation}
\end{itemize}
Subtracting~\eqref{eq:D_ub} from~\eqref{eq:C_lb} and substituting $n_1 = k + \Delta_{\mathrm{ex}} + 2(1 - \nu)$ from Lemma~\ref{lem:handshaking} gives the fundamental inequality
\begin{equation}\label{eq:master_CD}
    C - D \ge \bigl(2(1 - \nu) + \Delta_{\mathrm{ex}}\bigr) n_2^+ + k^2 + 2(1 - \nu) k + n_2^{(0)} k + (\Delta_{\mathrm{ex}} - k_{\ge 4}) k + \frac{k_{\ge 4}(k_{\ge 4} + 1)}{2}.
\end{equation}
Since $\nu \in \{0,1\}$ and $\Delta_{\mathrm{ex}} \ge k_{\ge 4} \ge 0$, every term on the right-hand side of~\eqref{eq:master_CD} is nonnegative.
\begin{itemize}[leftmargin=1.5em]
    \item If $\nu = 0$ ($G$ is a tree with $n \ge 3$): either $k \ge 1$, giving $C - D \ge k^2 + 2k \ge 3$, or $k = 0$, in which case $G \cong P_n$, $n_2^+ = n - 2 \ge 1$, and~\eqref{eq:master_CD} gives $C - D \ge 2(n-2) \ge 2$.
    \item If $\nu = 1$ ($G$ is a non-regular connected unicyclic graph with $n \ge 4$): because $G$ is connected and non-regular with average degree $2$, it must contain at least one vertex of degree $\ge 3$, so $k \ge 1$. Then~\eqref{eq:master_CD} gives $C - D \ge k^2 \ge 1$.
\end{itemize}
In both cases, $C - D \ge 1$. Since $D \ge 0$, we have $C + D \ge 1$ automatically, so $\gamma(G) = \frac{C - D}{C + D} > 0$ is well-defined. Moreover, $C - D \ge 1$ guarantees that neither $d$ nor $\CB$ is constant on $V(G)$, so $\tau_b(G)$ is also well-defined and strictly positive.
\end{proof}

\begin{remark}
Equation~\eqref{eq:master_CD} reveals exactly \emph{why} the phase transition occurs at $\nu = 2$: the factor $2(1-\nu)$ shifts from $+2$ on trees (imposing a $2n_2^+$ penalty on degree-$2$ vertices) to $0$ on unicyclic graphs (leaving only the $k^2$ barrier), and turns negative ($-2$) at $\nu = 2$, allowing $n_1 = 0$ and permitting $D$ to overtake $C$ linearly in $n_2^+$.
\end{remark}

\section{Sharp Asymptotic Scaling on Trees and Unicyclic Graphs}\label{sec:asymp}

\subsection{Exact Constant \texorpdfstring{$\sqrt{2}$}{sqrt(2)} for Trees (Proof of Theorem~\ref{thm:trees_asymp})}

\begin{proof}[Proof of Theorem~\ref{thm:trees_asymp}]
\emph{Lower bound.} Let $T \in \Tcal_n$ ($n \ge 3$). Recall that $n_2^{(0)} = 0$, $n_2^+ = n_2$, and $n = n_1 + n_2 + k = 2k + \Delta_{\mathrm{ex}} + n_2 + 2$. If $k = 0$ (so $T \cong P_n$) or $D = 0$, then $\gamma(T) = 1 > \frac{\sqrt{2}}{\sqrt{n} + \sqrt{2}}$. Assume therefore that $k \ge 1$ and $D \ge 1$.

Set $S = n_2 + k_{\ge 4} \ge 1$. Since $k_{\ge 4} \le \Delta_{\mathrm{ex}}$, we have
\[
    S \le n_2 + \Delta_{\mathrm{ex}} = n - 2k - 2 < n.
\]
From~\eqref{eq:D_ub}, we obtain
\[
    D \le k n_2 + k k_{\ge 4} - \frac{k_{\ge 4}(k_{\ge 4}+1)}{2} \le k(n_2 + k_{\ge 4}) = kS.
\]
On the other hand, setting $\nu = 0$ in~\eqref{eq:master_CD}, dropping the nonnegative terms $\Delta_{\mathrm{ex}} n_2$, $(\Delta_{\mathrm{ex}} - k_{\ge 4})k$, and $\binom{k_{\ge 4}+1}{2}$, and noting that $2k \ge 2k_{\ge 4}$, we obtain
\[
    C - D \ge 2n_2 + k^2 + 2k \ge 2(n_2 + k_{\ge 4}) + k^2 = 2S + k^2.
\]
Applying the AM--GM inequality and $S < n$ yields
\[
    \frac{C - D}{D} \ge \frac{2S + k^2}{kS} = \frac{2}{k} + \frac{k}{S} > \frac{2}{k} + \frac{k}{n} \ge 2\sqrt{\frac{2}{n}}.
\]
Consequently,
\[
    \gamma(T) = \frac{C - D}{(C - D) + 2D} = \frac{1}{1 + \frac{2D}{C - D}} > \frac{1}{1 + \sqrt{n/2}} = \frac{\sqrt{2}}{\sqrt{n} + \sqrt{2}},
\]
which immediately gives $\liminf_{n \to \infty} \sqrt{n}\min_{T \in \Tcal_n} \gamma(T) \ge \sqrt{2}$.

\emph{Matching upper bound.} For integers $m \ge 1$ and $p \ge 1$, construct the \emph{double-caterpillar-on-a-path} $DC(m,p)$ as follows: take two disjoint copies of a $3$-regular-spine caterpillar~\cite{HararySchwenk1973}, each consisting of a spine path $w_1 w_2 \dots w_m$ with one pendant leaf attached to every $w_i$ ($1 \le i \le m$) plus one extra pendant leaf attached to $w_m$ (so each caterpillar has $2m+1$ vertices: $m$ vertices of degree $3$ once $w_1$ is joined to the bridge, and $m+1$ leaves). Join the two root spine vertices $w_1, w_1'$ by an internal path $u_1 u_2 \dots u_p$ of $p$ vertices of degree $2$ (illustrated for $DC(2,4)$ in Figure~\ref{fig:witnesses}(b)). The resulting tree has
\[
    n = 4m + 2 + p, \qquad n_1 = 2m + 2, \qquad n_2 = p, \qquad k = k_3 = 2m, \qquad \Delta_{\mathrm{ex}} = 0.
\]
Let $1 \le i \le m$ index the spine vertices of either caterpillar from the bridge root ($i=1$) to the outer end ($i=m$). Deleting $w_i$ leaves three components of sizes $1$, $2(m-i)+1$, and $n - 2(m-i) - 3$. By~\eqref{eq:tree_cb},
\[
    \CB(w_i) = \bigl(2(m-i)+1\bigr) + \bigl(2(m-i)+2\bigr)\bigl(n - 2(m-i) - 3\bigr).
\]
For $p \ge 2m$, we have $2m < n/2$, so $\CB(w_i)$ is maximized at the bridge roots $w_1, w_1'$ ($i=1$):
\[
    \max_{v \in V_3} \CB(v) = \CB(w_1) = (2m - 1) + 2m(n - 2m - 1) = 2m(n - 2m) - 1.
\]
Meanwhile, the minimum betweenness among all $p$ degree-$2$ path vertices is attained at the endpoints $u_1, u_p$, whose deletion yields components of sizes $2m + 1$ and $n - 2m - 2$:
\[
    \min_{u \in V_2} \CB(u) = \CB(u_1) = (2m + 1)(n - 2m - 2).
\]
Subtracting gives
\[
    \CB(u_1) - \CB(w_1) = (2m + 1)(n - 2m - 2) - 2m(n - 2m) + 1 = n - 6m - 1 = p - 2m + 1 > 0
\]
whenever $p \ge 2m$. Thus, for all $p \ge 2m$, \emph{every} degree-$2$ vertex strictly outranks \emph{every} degree-$3$ vertex in betweenness. Since all branch vertices share degree $3$ (creating zero pairs of distinct degrees inside $V_3$), the exact pair counts are
\[
    C = n_1(n_2 + k) = (2m + 2)(p + 2m), \qquad D = k n_2 = 2mp,
\]
yielding
\[
    \gamma\bigl(DC(m,p)\bigr) = \frac{2p + 4m^2 + 4m}{(4m + 2)p + 4m^2 + 4m}.
\]
For any integer $n \ge 22$, choose $m = \lfloor \sqrt{n/2} \rfloor \ge 3$ and $p = n - 4m - 2$. Since $n \ge 22$ ensures $n - 6\sqrt{n/2} - 2 \ge 0$, we have $p \ge 2m$ for all $n \ge 22$. As $n \to \infty$, $m = \sqrt{n/2} + O(1)$, $p = n - O(\sqrt{n})$, $2p + 4m^2 + 4m = 4n + O(\sqrt{n})$, and $(4m+2)p + 4m^2 + 4m = 2\sqrt{2}\,n^{3/2} + O(n)$. Hence
\[
    \sqrt{n}\,\gamma\bigl(DC(m,p)\bigr) = \frac{4n^{3/2} + O(n)}{2\sqrt{2}\,n^{3/2} + O(n)} = \sqrt{2} + O(n^{-1/2}) \longrightarrow \sqrt{2}.
\]
Combining the lower and upper bounds establishes $\lim_{n \to \infty} \sqrt{n}\min_{T \in \Tcal_n} \gamma(T) = \sqrt{2}$.
\end{proof}

\subsection{The \texorpdfstring{$\Theta(n^{-1})$}{Theta(1/n)} Floor on Unicyclic Graphs (Proof of Theorem~\ref{thm:unicyclic})}

\begin{proof}[Proof of Theorem~\ref{thm:unicyclic}]
\emph{Lower bound.} Let $G \in \Ucal_n^{\mathrm{nr}}$ ($n \ge 4$, $\nu = 1$). Because $G$ is non-regular, $k \ge 1$. If $D = 0$, then $\gamma(G) = 1 \ge \frac{1}{2n-3}$. Assume $D \ge 1$. Setting $\nu = 1$ in~\eqref{eq:master_CD} and keeping only the term $k^2$ gives
\[
    C - D \ge k^2.
\]
Meanwhile, from Lemma~\ref{lem:handshaking} we have $n_1 = k + \Delta_{\mathrm{ex}}$, so $n = n_1 + n_2^+ + n_2^{(0)} + k = 2k + \Delta_{\mathrm{ex}} + n_2^+ + n_2^{(0)}$, giving $n_2^+ + \Delta_{\mathrm{ex}} = n - 2k - n_2^{(0)} \le n - 2k$. Using~\eqref{eq:D_ub} and $k_{\ge 4} \le \Delta_{\mathrm{ex}}$,
\[
    D \le k(n_2^+ + k_{\ge 4}) \le k(n_2^+ + \Delta_{\mathrm{ex}}) \le k(n - 2k).
\]
Dividing by $C - D \ge k^2$ and using $k \ge 1$ yields
\[
    \frac{D}{C - D} \le \frac{k(n - 2k)}{k^2} = \frac{n}{k} - 2 \le n - 2.
\]
Therefore,
\[
    \gamma(G) = \frac{1}{1 + \frac{2D}{C - D}} \ge \frac{1}{1 + 2(n - 2)} = \frac{1}{2n - 3}.
\]

\emph{Upper bound via the Triangle--Cherry family $U_n^*$.} For $n \ge 8$, let $U_n^* = C_3 - P_{n-5} - K_{1,2}$ be obtained by taking a triangle $C_3$ on $\{a,b,v_0\}$, a cherry $K_{1,2}$ with degree-$3$ center $v_1$ and two leaves $\{\ell_1,\ell_2\}$, and connecting $v_0$ to $v_1$ by a path $v_0 u_1 u_2 \dots u_{n-6} v_1$ with $n - 6 \ge 2$ internal vertices of degree~$2$ (see Figure~\ref{fig:witnesses}(c)). Then $n_1 = 2$, $n_2^{(0)} = 2$ (vertices $a,b$), $n_2^+ = n - 6$, and $k = k_3 = 2$ (vertices $v_0, v_1$).

Direct shortest-path counting gives:
\begin{itemize}[nosep,leftmargin=1.5em]
    \item $\CB(\ell_1) = \CB(\ell_2) = \CB(a) = \CB(b) = 0$ (all four vertices are simplicial);
    \item $\CB(v_0) = 2(n - 3) = 2n - 6$ (since $a$ and $b$ are adjacent, only pairs between $\{a,b\}$ and $V \setminus \{a,b,v_0\}$ traverse $v_0$);
    \item $\CB(v_1) = 2(n - 3) + 1 = 2n - 5$ (pairs between $\{\ell_1,\ell_2\}$ and $V \setminus \{\ell_1,\ell_2,v_1\}$, plus the pair $\{\ell_1,\ell_2\}$ itself);
    \item $\CB(u_j) = (j + 2)(n - 3 - j)$ for $1 \le j \le n - 6$, minimized at $j \in \{1, n - 6\}$ where $\CB(u_1) = 3(n - 4) = 3n - 12$.
\end{itemize}
Since $n \ge 8$, we have $\CB(u_1) = 3n - 12 > 2n - 5 = \CB(v_1) > \CB(v_0) > 0$. Thus every internal path vertex $u_j \in V_2^+$ strictly outranks both degree-$3$ vertices $v_0, v_1$, while $v_0$ and $v_1$ are tied in degree. Consequently,
\[
    C(U_n^*) = n_1(n_2^+ + k) + n_2^{(0)} k = 2(n - 4) + 4 = 2n - 4, \qquad D(U_n^*) = k n_2^+ = 2(n - 6) = 2n - 12,
\]
and therefore
\[
    \gamma(U_n^*) = \frac{(2n - 4) - (2n - 12)}{(2n - 4) + (2n - 12)} = \frac{8}{4n - 16} = \frac{2}{n - 4}. \qedhere
\]
\end{proof}

\begin{remark}
By contrast, the classical tadpole graph $T_{3,n-3}$ (a triangle $C_3$ with an attached path of $n-3$ edges) has $k = 1$, $n_1 = 1$, $n_2^{(0)} = 2$, and $n_2^+ = n - 4$; its two degree-$2$ path vertices nearest the leaf have betweenness $n-2$ and $2n-6 \le \CB(v_0) = 2n-6$, giving $C = n$, $D = n - 6$, and $\gamma(T_{3,n-3}) = \frac{3}{n - 3}$ for $n \ge 7$. The triangle--cherry $U_n^*$ strictly improves this leading constant from $3$ to $2$ and coincides with the exact exhaustive minimizer of $\gamma$ over $\Ucal_n^{\mathrm{nr}}$ for all $n \in \{8, 9, 10\}$ (Table~\ref{tab:cyc_census}).
\end{remark}

\section{The Bicyclic Sign Flip and Exact Total Rank Reversal}\label{sec:bicyclic_hourglass}

\subsection{Bicyclic Sign Flip at \texorpdfstring{$\nu = 2$}{nu = 2} (Proof of Theorem~\ref{thm:bicyclic})}

\begin{proof}[Proof of Theorem~\ref{thm:bicyclic}]
For $n \ge 7$, let $D_n = C_3 - P_{n-5} - C_3$ consist of two disjoint triangles $\{a_1, b_1, v_1\}$ and $\{a_2, b_2, v_2\}$ joined by a path $v_1 u_1 u_2 \dots u_{n-6} v_2$ with $t = n - 6 \ge 1$ internal vertices (see Figure~\ref{fig:witnesses}(d)). Clearly $\nu(D_n) = 2$, $n_1 = 0$, $n_2^{(0)} = 4$ (vertices $a_1, b_1, a_2, b_2$), $n_2^+ = n - 6$, and $k = k_3 = 2$ (vertices $v_1, v_2$).

Direct geodesic counting yields:
\begin{itemize}[nosep,leftmargin=1.5em]
    \item $\CB(a_1) = \CB(b_1) = \CB(a_2) = \CB(b_2) = 0$;
    \item $\CB(v_1) = \CB(v_2) = 2(n - 3) = 2n - 6$;
    \item $\CB(u_j) = (j + 2)(n - 3 - j)$ for $1 \le j \le n - 6$, whose minimum is $\CB(u_1) = 3(n - 4) = 3n - 12$.
\end{itemize}
Because $n \ge 7$, $\CB(u_1) = 3n - 12 > 2n - 6 = \CB(v_1) = \CB(v_2) > 0$. Every internal path vertex strictly beats both degree-$3$ junctions, while the four simplicial triangle vertices are strictly concordant with both junctions. Hence
\[
    C(D_n) = 4 \cdot 2 = 8, \qquad D(D_n) = 2(n - 6), \qquad \gamma(D_n) = \frac{8 - 2(n - 6)}{8 + 2(n - 6)} = \frac{10 - n}{n - 2}.
\]
For $n = 10$, $C = D = 8$ gives $\gamma(D_{10}) = \tau_b(D_{10}) = 0$; direct mid-rank evaluation also gives $\rho(D_{10}) = 0$ (as the four simplicial vertices have ranks $1,\dots,4$, the two degree-$3$ vertices have ranks $5,6$, and the four path vertices have ranks $7,\dots,10$, placing the degree-$3$ class symmetrically at the mean rank $5.5$). For $n = 11$, $\gamma(D_{11}) = -\frac{1}{9} < 0$, and as $n \to \infty$, $\gamma(D_n) = -1 + \frac{8}{n-2} \to -1$.

Finally, exact rational Brandes enumeration over all $3{,}803$ non-isomorphic connected bicyclic graphs with $4 \le n \le 10$ (Table~\ref{tab:cyc_census}) confirms that zero bicyclic graphs of order $n \le 10$ have $C < D$ (or $\rho < 0$) and that $D_{10}$ is the unique bicyclic graph of order $10$ with $C = D$. Hence $n = 11$ is globally minimal over $\Bcal_n$.
\end{proof}

\subsection{Hourglass Clique-Joins and Exact Total Reversal (Proof of Theorem~\ref{thm:hourglass})}

To achieve simultaneous exact reversal $\gamma(G) = \tau_b(G) = \rho(G) = -1$ across an arbitrary number $k \ge 3$ of distinct degree classes, every vertex in each degree class must share the exact same betweenness value, and betweenness must increase strictly as degree decreases. We realize this via symmetric layered graphs whose automorphism orbits~\cite{GodsilRoyle2001} align with both invariants.

\begin{definition}[Hourglass Clique-Join]
For $r \ge 2$ and positive integers $n_0, n_1, \dots, n_r$, define the \emph{hourglass clique-join} $H(n_0, n_1, \dots, n_r)$ as the graph on $2r + 1$ disjoint vertex layers $L_0, L_1, \dots, L_{2r}$ with $|L_j| = |L_{2r-j}| = n_j$ ($0 \le j \le r$), where:
\begin{enumerate}[label=(\arabic*),nosep,leftmargin=2em]
    \item the two outer layers $L_0$ and $L_{2r}$ induce cliques $K_{n_0}$;
    \item every interior layer $L_1, \dots, L_{2r-1}$ is an independent set $\overline{K_{|L_j|}}$;
    \item all edges between consecutive layers $L_j$ and $L_{j+1}$ ($0 \le j \le 2r - 1$) are present (complete bipartite joins), and no edges join non-consecutive layers.
\end{enumerate}
\end{definition}

For convenience, set $n_{r+1} \coloneqq n_{r-1}$ and $n_{r+2} \coloneqq n_{r-2}$ by reflection symmetry.

\begin{lemma}[Exact Betweenness Formula for Hourglass Clique-Joins]\label{lem:hg_formula}
In $G = H(n_0, n_1, \dots, n_r)$ ($r \ge 2$), all vertices in $L_j \cup L_{2r-j}$ ($0 \le j \le r$) belong to the same automorphism orbit. Their common degree is
\begin{equation}\label{eq:hg_deg}
    d_0 = n_0 - 1 + n_1, \qquad d_j = n_{j-1} + n_{j+1} \quad (1 \le j \le r - 1), \qquad d_r = 2 n_{r-1},
\end{equation}
and their common exact betweenness centrality is
\begin{equation}\label{eq:hg_cb}
    \CB(L_j) = \frac{A_j B_j}{n_j} + \mathbf{1}_{[j \ge 2]} \frac{\binom{n_{j-1}}{2}}{n_{j-2} + n_j} + \frac{\binom{n_{j+1}}{2}}{n_j + n_{j+2}},
\end{equation}
where $A_j = \sum_{a=0}^{j-1} |L_a|$ and $B_j = \sum_{b=j+1}^{2r} |L_b|$ are the total vertex counts strictly to the left and strictly to the right of $L_j$.
\end{lemma}

\begin{proof}
Symmetry within each layer and reflection $L_j \leftrightarrow L_{2r-j}$ guarantee that $L_j \cup L_{2r-j}$ is a single orbit, and~\eqref{eq:hg_deg} follows immediately from the definition. To derive~\eqref{eq:hg_cb}, fix $v \in L_j$ ($0 \le j \le r$) and classify all unordered pairs $\{x,y\} \subseteq V(G) \setminus \{v\}$ by the layers $x \in L_a$, $y \in L_b$ ($a \le b$):
\begin{itemize}[leftmargin=1.5em]
    \item \emph{Adjacent layers ($b = a + 1$) or outer-clique pairs ($a = b \in \{0, 2r\}$):} $\dist(x,y) = 1$, contributing $0$ to $\CB(v)$.
    \item \emph{Cross-layer pairs ($b - a \ge 2$):} Because edges only join consecutive layers and consecutive joins are complete bipartite, $\dist(x,y) = b - a$, and shortest $x$--$y$ paths are in bijection with sequences choosing one vertex from each intermediate layer $L_{a+1}, \dots, L_{b-1}$. Thus $v \in L_j$ lies on shortest $x$--$y$ paths if and only if $a < j < b$, in which case $\frac{\sigma_{xy}(v)}{\sigma_{xy}} = \frac{1}{n_j}$. Summing over all $A_j B_j$ such pairs contributes $\frac{A_j B_j}{n_j}$.
    \item \emph{Same interior layer ($a = b \in \{1, \dots, 2r-1\}$):} Since $L_a$ is an independent set, $\dist(x,y) = 2$, and the shortest $x$--$y$ paths are precisely the paths of length~$2$ via any vertex in $L_{a-1} \cup L_{a+1}$, giving $\sigma_{xy} = |L_{a-1}| + |L_{a+1}|$. Thus $v \in L_j$ receives $\frac{1}{|L_{a-1}| + |L_{a+1}|}$ from each of the $\binom{|L_a|}{2}$ pairs in $L_a$ precisely when $a = j - 1$ (provided $j - 1 \ge 1$, i.e., $j \ge 2$) or $a = j + 1$ (always valid since $j + 1 \le r + 1 \le 2r - 1$ for $r \ge 2$).
\end{itemize}
Summing the cross-layer and intra-layer contributions yields~\eqref{eq:hg_cb}.
\end{proof}

\begin{figure}[ht]
\centering
\includegraphics[width=0.95\textwidth]{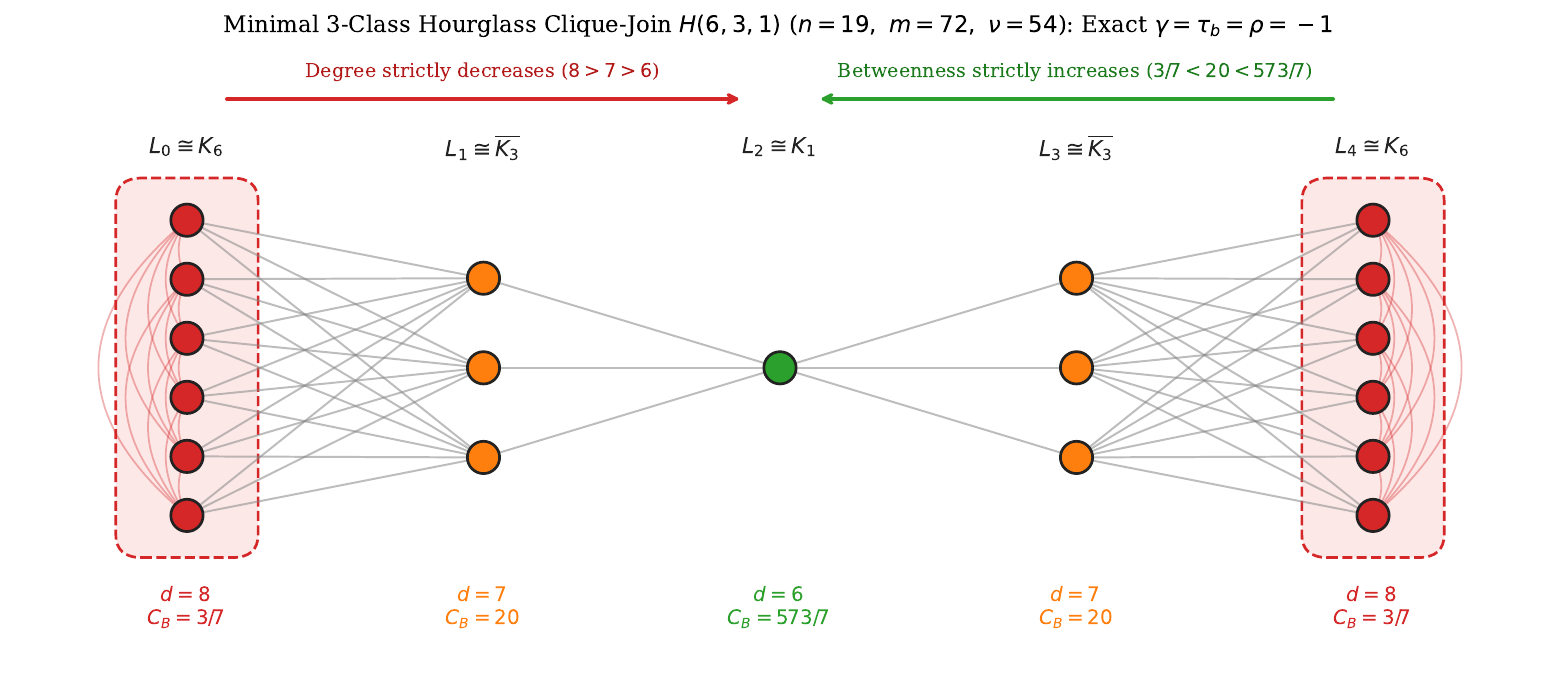}
\caption{Minimal $3$-class hourglass clique-join $H(6,3,1)$ ($n=19$, $m=72$, $\nu=54$), attaining exact total rank reversal $\gamma = \tau_b = \rho = -1$ with degree classes $(8,7,6)$ and exact betweenness profile $(\frac{3}{7}, 20, \frac{573}{7})$.}
\label{fig:hourglass}
\end{figure}

\begin{proof}[Proof of Theorem~\ref{thm:hourglass}]
Fix $k \ge 3$, set $r = k - 1 \ge 2$, and choose the geometric layer sizes $n_j = 3^{r - j}$ for $0 \le j \le r$. The graph $G = H(3^r, 3^{r-1}, \dots, 3, 1)$ has total order $N = 2\sum_{i=0}^{r-1} 3^{r-i} + 1 = 3^{r+1} - 2$.

\emph{Strict decrease of degrees.} By~\eqref{eq:hg_deg}:
\begin{itemize}[nosep,leftmargin=1.5em]
    \item $d_0 = 3^r - 1 + 3^{r-1} = 12 \cdot 3^{r-2} - 1$, while $d_1 = 3^r + 3^{r-2} = 10 \cdot 3^{r-2}$, so $d_0 - d_1 = 2 \cdot 3^{r-2} - 1 \ge 1 > 0$;
    \item for $1 \le j \le r - 2$, $d_j = 3^{r-j+1} + 3^{r-j-1} = 10 \cdot 3^{r-j-1}$, which strictly decreases with $j$;
    \item $d_{r-1} = 3^2 + 3^0 = 10 > 6 = 2 \cdot 3^1 = d_r$.
\end{itemize}
Hence $d_0 > d_1 > \dots > d_r$, giving exactly $k = r + 1$ distinct degree classes $L_j \cup L_{2r-j}$.

\emph{Strict increase of betweenness.} Denote the cross-layer term by $\mathrm{Cr}_j = \frac{A_j B_j}{n_j}$ and the intra-layer sum in~\eqref{eq:hg_cb} by $\mathrm{In}_j$, so $\CB(L_j) = \mathrm{Cr}_j + \mathrm{In}_j$.
\begin{enumerate}[label=(\alph*),leftmargin=1.8em]
    \item For $j = 0$: $A_0 = 0$, so $\CB(L_0) = \mathrm{In}_0 = \frac{\binom{3^{r-1}}{2}}{3^r + 3^{r-2}} < \frac{3^{2r-2}}{2 \cdot 3^r} = \frac{3^{r-2}}{2}$. Meanwhile, for $j = 1$, $A_1 = 3^r$ and $B_1 = N - 3^r - 3^{r-1} = \frac{3^{r+1} + 3^{r-1} - 4}{2} \ge 13$ (for $r \ge 2$), so $\CB(L_1) \ge \mathrm{Cr}_1 = 3 B_1 > 3^{r+1} > \CB(L_0)$.
    \item For any $1 \le j \le r - 1$: first note that
    \[
        A_j = \sum_{a=0}^{j-1} 3^{r-a} = \frac{3^{r+1} - 3^{r-j+1}}{2}, \qquad B_j = N - A_j - n_j = \frac{3^{r+1} + 3^{r-j} - 4}{2}.
    \]
    Since $r \ge 2$ and $j \ge 1$, we have $B_j \ge \frac{3^{r+1} - 3}{2}$ while $n_{j+1} = 3^{r-j-1} \le 3^{r-2} = \frac{3^{r+1}}{27}$. Thus
    \[
        \frac{B_{j+1}}{B_j} = 1 - \frac{n_{j+1}}{B_j} \ge 1 - \frac{2 \cdot 3^{r-2}}{3^{r+1} - 3} \ge \frac{12}{13} > \frac{2}{3}
    \]
    (with equality $\frac{12}{13}$ attained at $r=2, j=1$). Since $A_{j+1} = A_j + n_j > A_j$ and $\frac{n_j}{n_{j+1}} = 3$, it follows that
    \[
        \mathrm{Cr}_{j+1} = \frac{n_j}{n_{j+1}} \cdot \frac{A_{j+1}}{A_j} \cdot \frac{B_{j+1}}{B_j}\,\mathrm{Cr}_j > 3 \cdot 1 \cdot \frac{2}{3}\,\mathrm{Cr}_j = 2\,\mathrm{Cr}_j.
    \]
    Next, bound the intra-layer terms for $1 \le j \le r - 1$:
    \[
        \mathrm{In}_j \le \frac{n_{j-1}^2}{2 n_{j-2}} + \frac{n_{j+1}^2}{2 n_j} \le \frac{3^{r-j}}{2} + \frac{3^{r-j-2}}{2} < 3^{r-j} = n_j \le 3^{r-1}
    \]
    (using $\mathrm{In}_1 = \frac{\binom{n_2}{2}}{n_1+n_3} < \frac{3^{r-3}}{2} < n_1$ when $j = 1$). On the other hand, $\mathrm{Cr}_j \ge \frac{A_1 B_j}{n_j} \ge 3 B_j \ge 3 \cdot 13 > 3^{r-1}$ for $r=2$, and generally $3 B_j > 3^{r+1} > n_j$ for all $r \ge 2$. Combining these estimates gives
    \[
        \CB(L_{j+1}) \ge \mathrm{Cr}_{j+1} > 2\,\mathrm{Cr}_j = \mathrm{Cr}_j + \mathrm{Cr}_j > \mathrm{Cr}_j + n_j > \mathrm{Cr}_j + \mathrm{In}_j = \CB(L_j).
    \]
\end{enumerate}
Thus $\CB(L_0) < \CB(L_1) < \dots < \CB(L_r)$ strictly. Because the degree classes and betweenness classes coincide identically in exact reverse order, $C(G) = 0 < D(G)$ and the mid-rank vectors are exact opposites, yielding $\gamma(G) = \tau_b(G) = \rho(G) = -1$.

Finally, for $k = 3$ ($r = 2$), exhaustive testing of small triples $(n_0, n_1, n_2)$ confirms that $H(6,3,1)$ ($n = 19, m = 72, \nu = 54$) is the minimum-order hourglass clique-join attaining $\gamma = \tau_b = \rho = -1$: by Lemma~\ref{lem:hg_formula}, its layers have degrees $(8, 7, 6)$ paired with exact betweenness values $(\frac{3}{7}, 20, \frac{573}{7})$ (Figure~\ref{fig:hourglass}).
\end{proof}

\begin{remark}[Two Degree Classes, $k=2$]
If only $\gamma(G) = -1$ is required (allowing intra-class betweenness variation within a degree class), much smaller graphs suffice. Taking two copies of $K_4 - e$, joining the two degree-$2$ vertices of each copy to a new apex vertex (producing two $5$-vertex gadgets in which all vertices except the two degree-$2$ apices have degree~$3$), and linking the two apices via a path of $s \ge 1$ degree-$2$ vertices yields a graph on $n = 10 + s$ vertices ($\nu = 6$) with only degrees $2$ and $3$. At $s = 1$ ($n = 11$), the single degree-$2$ bridge vertex has $\CB = 25$ while all ten degree-$3$ vertices have $\CB \in \{\frac{1}{3}, 7, \frac{73}{3}\}$, giving exact $\gamma = -1$ (with $\tau_b = -0.4880$ and $\rho = -0.5257$).
\end{remark}

\section{Exact Rational Computational Census and Open Problems}\label{sec:comp}

To verify all finite-order classifications without floating-point tie-breaking artifacts, we implemented Brandes' algorithm~\cite{Brandes2001} in exact rational arithmetic (\texttt{fractions.Fraction}) alongside the $O(n)$ integer tree recursion~\eqref{eq:tree_cb}, mapping exact rational betweenness values to their exact ordinal tie classes before computing $\gamma$, $\tau_b$, and $\rho$. Non-isomorphic unicyclic and bicyclic graphs were generated by iterative single-edge augmentation from all non-isomorphic trees~\cite{Cayley1889,Otter1948,Wright1986} with canonical isomorphism pruning via \texttt{pynauty}/\texttt{nauty}~\cite{McKayPiperno2014}.

\begin{figure}[ht]
\centering
\includegraphics[width=\textwidth]{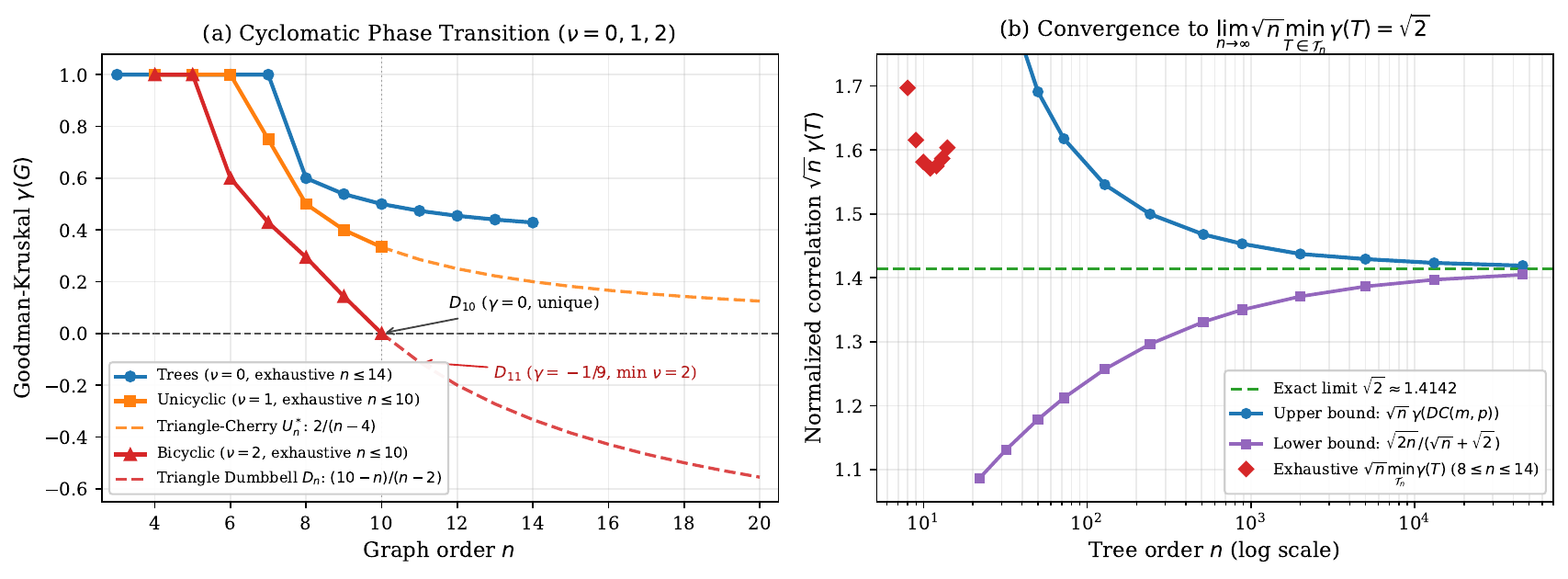}
\caption{(a) Exact exhaustive minimum Goodman--Kruskal $\gamma(G)$ across trees ($\nu=0$, $n \le 14$), non-regular unicyclic graphs ($\nu=1$, $n \le 10$), and bicyclic graphs ($\nu=2$, $n \le 10$), extended by the exact formulas for $U_n^*$ and $D_n$. (b) Convergence of $\sqrt{n}\,\gamma(DC(m,p))$ and the lower bound $\frac{\sqrt{2n}}{\sqrt{n}+\sqrt{2}}$ to the exact tree limit $\sqrt{2}$.}
\label{fig:phase_transition}
\end{figure}

Tables~\ref{tab:tree_census} and~\ref{tab:cyc_census} summarize the complete exhaustive census across $5{,}445$ trees ($3 \le n \le 14$), $1{,}039$ unicyclic graphs ($4 \le n \le 10$), and $3{,}803$ bicyclic graphs ($4 \le n \le 10$). Table~\ref{tab:hourglass_census} reports exact rational parameters for representative hourglass clique-joins across $k \in \{3,4,5\}$, and we also audited all $994$ connected graphs of order $3 \le n \le 7$ from the Graph Atlas~\cite{ReadWilson1998}: for unrestricted $\nu$, negative rank correlation first appears at $n = 7$ (with four negative graphs, minimum $\gamma = -\frac{3}{5}$ and $\rho = -0.5292$ at $\nu = 6$, and zero graphs attaining $\gamma = -1$ for $n \le 7$).

\begin{table}[ht]
\centering
\caption{Exact exhaustive census over all $5{,}445$ non-isomorphic trees of order $3 \le n \le 14$ ($\nu = 0$). In every case, $C - D > 0$ and $\rho > 0$. The last column counts trees with a unique degree-$2$ maximum-betweenness vertex distinct from the unique maximum-degree vertex (Proposition~\ref{prop:parity}).}
\label{tab:tree_census}
\small
\begin{tabular}{@{}rrrrrrrrr@{}}
\toprule
$n$ & $|\Tcal_n|$ & $\min(C-D)$ & $\min \gamma$ & $\sqrt{n}\min\gamma$ & $\min \tau_b$ & $\min \rho$ & $\#(\rho<0)$ & Hub--broker \\
\midrule
3  & 1     & 2  & $1$     & 1.7321 & 1.0000 & 1.0000 & 0 & 0 \\
4  & 2     & 3  & $1$     & 2.0000 & 1.0000 & 1.0000 & 0 & 0 \\
5  & 3     & 4  & $1$     & 2.2361 & 0.8660 & 0.9129 & 0 & 0 \\
6  & 6     & 5  & $1$     & 2.4495 & 0.8165 & 0.8660 & 0 & 0 \\
7  & 11    & 6  & $1$     & 2.6458 & 0.7454 & 0.8126 & 0 & 0 \\
8  & 23    & 7  & $3/5$   & 1.6971 & 0.6000 & 0.7746 & 0 & 0 \\
9  & 47    & 8  & $7/13$  & 1.6154 & 0.5189 & 0.7043 & 0 & 1 \\
10 & 106   & 9  & $1/2$   & 1.5811 & 0.4714 & 0.6489 & 0 & 0 \\
11 & 235   & 10 & $9/19$  & 1.5710 & 0.4305 & 0.6016 & 0 & 5 \\
12 & 551   & 11 & $5/11$  & 1.5746 & 0.4029 & 0.5636 & 0 & 0 \\
13 & 1{,}301 & 12 & $11/25$ & 1.5864 & 0.3773 & 0.5304 & 0 & 8 \\
14 & 3{,}159 & 13 & $3/7$   & 1.6036 & 0.3586 & 0.5025 & 0 & 0 \\
\bottomrule
\end{tabular}
\end{table}

\begin{table}[ht]
\centering
\caption{Exact exhaustive census over all non-isomorphic connected unicyclic ($\nu=1$) and bicyclic ($\nu=2$) graphs of order $4 \le n \le 10$ (excluding regular graphs). At $n = 10, \nu = 2$, $D_{10}$ is the unique graph attaining $\gamma = \tau_b = \rho = 0$.}
\label{tab:cyc_census}
\small
\begin{tabular}{@{}rrrrrrrrrr@{}}
\toprule
$n$ & $\nu$ & Total graphs & $\min(C-D)$ & $\min \gamma$ & $\min \tau_b$ & $\min \rho$ & $\#(\gamma<0)$ & $\#(\gamma=0)$ & $\#(\rho<0)$ \\
\midrule
4  & 1 & 2     & 3 & $1$    & $+0.7746$ & $+0.8165$ & 0 & 0 & 0 \\
5  & 1 & 5     & 4 & $1$    & $+0.7071$ & $+0.7454$ & 0 & 0 & 0 \\
6  & 1 & 13    & 5 & $1$    & $+0.6030$ & $+0.6390$ & 0 & 0 & 0 \\
7  & 1 & 33    & 6 & $3/4$  & $+0.4388$ & $+0.4901$ & 0 & 0 & 0 \\
8  & 1 & 89    & 6 & $1/2$  & $+0.3470$ & $+0.3963$ & 0 & 0 & 0 \\
9  & 1 & 240   & 6 & $2/5$  & $+0.2782$ & $+0.3278$ & 0 & 0 & 0 \\
10 & 1 & 657   & 6 & $1/3$  & $+0.2330$ & $+0.2784$ & 0 & 0 & 0 \\
\midrule
4  & 2 & 1     & 4 & $1$    & $+1.0000$ & $+1.0000$ & 0 & 0 & 0 \\
5  & 2 & 5     & 4 & $1$    & $+0.8018$ & $+0.8839$ & 0 & 0 & 0 \\
6  & 2 & 19    & 5 & $3/5$  & $+0.5017$ & $+0.5880$ & 0 & 0 & 0 \\
7  & 2 & 67    & 6 & $3/7$  & $+0.3554$ & $+0.4321$ & 0 & 0 & 0 \\
8  & 2 & 236   & 4 & $5/17$ & $+0.2294$ & $+0.2722$ & 0 & 0 & 0 \\
9  & 2 & 797   & 2 & $1/7$  & $+0.1010$ & $+0.1091$ & 0 & 0 & 0 \\
10 & 2 & 2{,}678 & 0 & $0$    & $+0.0000$ & $+0.0000$ & 0 & 1 & 0 \\
\bottomrule
\end{tabular}
\end{table}

\begin{table}[ht]
\centering
\caption{Exact rational layer profiles for hourglass clique-joins $H(n_0,\dots,n_r)$ attaining $\gamma = \tau_b = \rho = -1$ across $k \in \{3,4,5\}$ distinct degree classes.}
\label{tab:hourglass_census}
\small
\begin{tabular}{@{}lrrcll@{}}
\toprule
Hourglass $H(n_0,\dots,n_r)$ & $n$ & $\nu$ & $k$ & Layer degrees $(d_0,\dots,d_r)$ & Exact $\CB(L_0),\dots,\CB(L_r)$ \\
\midrule
$H(6,3,1)$ & 19 & 54 & 3 & $(8, 7, 6)$ & $\frac{3}{7},\; 20,\; \frac{573}{7}$ \\
$H(9,4,2,1)$ & 31 & 134 & 4 & $(12, 11, 5, 4)$ & $\frac{6}{11},\; \frac{407}{10},\; \frac{1150}{11},\; \frac{1127}{5}$ \\
$H(27,9,3,1)$ & 79 & 1{,}170 & 4 & $(35, 30, 10, 6)$ & $\frac{6}{5},\; \frac{1293}{10},\; \frac{2406}{5},\; \frac{7608}{5}$ \\
$H(18,8,4,2,1)$ & 65 & 614 & 5 & $(25, 22, 10, 5, 4)$ & $\frac{14}{11},\; \frac{1767}{20},\; \frac{25187}{110},\; \frac{2478}{5},\; \frac{5122}{5}$ \\
\bottomrule
\end{tabular}
\end{table}

Our results naturally raise four concrete open problems in extremal metric graph theory:
\begin{enumerate}[leftmargin=1.8em]
    \item \textbf{Spearman Positivity for $\nu \in \{0,1\}$:} Every tree with $n \le 14$ and every non-regular unicyclic graph with $n \le 10$ satisfies $\rho(G) > 0$. Does $\rho(G) > 0$ hold unconditionally for all $G \in \Tcal_n \cup \Ucal_n^{\mathrm{nr}}$, or can Spearman's $\rho$ split signs with Kendall's $\tau_b$ on a sufficiently large tree or unicyclic graph?
    \item \textbf{Exact Unicyclic Asymptotic Constant:} Theorem~\ref{thm:unicyclic} traps the asymptotic constant $c_1 \coloneqq \liminf_{n \to \infty}\, n\min_{G \in \Ucal_n^{\mathrm{nr}}} \gamma(G)$ inside the interval $[\frac{1}{2}, 2]$. Based on the exhaustive minimality of $U_n^*$ for $n \in \{8,9,10\}$ and the fact that any cycle $C_\ell$ of length $\ell \ge 4$ induces strictly concordant non-junction cycle vertices, we conjecture that $c_1 = 2$, attained asymptotically by the triangle--cherry family $U_n^*$.
    \item \textbf{Global Extremality of $D_n$ in $\Bcal_n$:} Is the triangle dumbbell $D_n = C_3 - P_{n-5} - C_3$ the unique global minimizer of $\gamma(G)$ over all bicyclic graphs of order $n$ for every $n \ge 10$?
    \item \textbf{Minimum Order for Simultaneous Total Reversal:} For each fixed degree diversity $k \ge 2$, what is the minimum order $n^*(k)$ (and minimum cyclomatic number $\nu^*(k)$) of a connected graph attaining $\gamma = \tau_b = \rho = -1$ simultaneously? In particular, is simultaneous $\tau_b = \rho = -1$ even realizable when $k = 2$?
\end{enumerate}

\section*{Data and Code Availability}
A self-contained Python verification notebook using exact integer and rational arithmetic (\texttt{fractions.Fraction}) that reproduces all census tables, asymptotic checks, and hourglass verifications is available from the author upon request.


\begin{thebibliography}{99}

\bibitem{Agresti2010}
A.~Agresti,
\newblock \emph{Analysis of Ordinal Categorical Data}, 2nd edition,
\newblock John Wiley \& Sons, Hoboken, NJ (2010).

\bibitem{AlbertBarabasi2002}
R.~Albert and A.-L.~Barab\'asi,
\newblock Statistical mechanics of complex networks,
\newblock \emph{Reviews of Modern Physics} \textbf{74} (2002), no.~1, 47--97.

\bibitem{Anthonisse1971}
J.~M.~Anthonisse,
\newblock The rush in a directed graph,
\newblock Technical Report BN 9/71, Stichting Mathematisch Centrum, Amsterdam (1971).

\bibitem{Barthelemy2004}
M.~Barth\'elemy,
\newblock Betweenness centrality in large complex networks,
\newblock \emph{The European Physical Journal B} \textbf{38} (2004), 163--168.

\bibitem{Bavelas1948}
A.~Bavelas,
\newblock A mathematical model for group structures,
\newblock \emph{Human Organization} \textbf{7} (1948), no.~3, 16--30.

\bibitem{Berge1973}
C.~Berge,
\newblock \emph{Graphs and Hypergraphs},
\newblock North-Holland, Amsterdam (1973).

\bibitem{BoldiVigna2014}
P.~Boldi and S.~Vigna,
\newblock Axioms for centrality,
\newblock \emph{Internet Mathematics} \textbf{10} (2014), no.~3--4, 222--262.

\bibitem{Bollobas1978}
B.~Bollob\'as,
\newblock \emph{Extremal Graph Theory},
\newblock Academic Press, London (1978).

\bibitem{Bonacich1987}
P.~Bonacich,
\newblock Power and centrality: A family of measures,
\newblock \emph{American Journal of Sociology} \textbf{92} (1987), no.~5, 1170--1182.

\bibitem{BondyMurty2008}
J.~A.~Bondy and U.~S.~R.~Murty,
\newblock \emph{Graph Theory},
\newblock Graduate Texts in Mathematics, vol.~244, Springer, New York (2008).

\bibitem{Borgatti2005}
S.~P.~Borgatti,
\newblock Centrality and network flow,
\newblock \emph{Social Networks} \textbf{27} (2005), no.~1, 55--71.

\bibitem{BorgattiEverett2006}
S.~P.~Borgatti and M.~G.~Everett,
\newblock A graph-theoretic perspective on centrality,
\newblock \emph{Social Networks} \textbf{28} (2006), no.~4, 466--484.

\bibitem{Brandes2001}
U.~Brandes,
\newblock A faster algorithm for betweenness centrality,
\newblock \emph{Journal of Mathematical Sociology} \textbf{25} (2001), no.~2, 163--177.

\bibitem{Cayley1889}
A.~Cayley,
\newblock A theorem on trees,
\newblock \emph{Quarterly Journal of Pure and Applied Mathematics} \textbf{23} (1889), 376--378.

\bibitem{ComellasGago2007}
F.~Comellas and S.~Gago,
\newblock The betweenness centrality of a graph,
\newblock Technical report, Universitat Polit\`ecnica de Catalunya (2007).

\bibitem{Diestel2017}
R.~Diestel,
\newblock \emph{Graph Theory}, 5th edition,
\newblock Graduate Texts in Mathematics, vol.~173, Springer, Berlin (2017).

\bibitem{Dirac1961}
G.~A.~Dirac,
\newblock On rigid circuit graphs,
\newblock \emph{Abhandlungen aus dem Mathematischen Seminar der Universit\"at Hamburg} \textbf{25} (1961), 71--76.

\bibitem{Entringer1976}
R.~C.~Entringer, D.~E.~Jackson, and D.~A.~Snyder,
\newblock Distance in graphs,
\newblock \emph{Czechoslovak Mathematical Journal} \textbf{26} (1976), no.~2, 283--296.

\bibitem{EverettBorgatti2005}
M.~G.~Everett and S.~P.~Borgatti,
\newblock Ego network betweenness,
\newblock \emph{Social Networks} \textbf{27} (2005), no.~1, 31--38.

\bibitem{Freeman1977}
L.~C.~Freeman,
\newblock A set of measures of centrality based on betweenness,
\newblock \emph{Sociometry} \textbf{40} (1977), no.~1, 35--41.

\bibitem{Freeman1979}
L.~C.~Freeman,
\newblock Centrality in social networks: Conceptual clarification,
\newblock \emph{Social Networks} \textbf{1} (1979), no.~3, 215--239.

\bibitem{Gago2012}
S.~Gago, J.~Hurajov\'a, and T.~Madaras,
\newblock Notes on the betweenness centrality of a graph,
\newblock \emph{Mathematica Slovaca} \textbf{62} (2012), no.~1, 1--12.

\bibitem{GodsilRoyle2001}
C.~Godsil and G.~Royle,
\newblock \emph{Algebraic Graph Theory},
\newblock Graduate Texts in Mathematics, vol.~207, Springer, New York (2001).

\bibitem{Goh2001}
K.-I.~Goh, B.~Kahng, and D.~Kim,
\newblock Universal behavior of load distribution in scale-free networks,
\newblock \emph{Physical Review Letters} \textbf{87} (2001), no.~27, 278701.

\bibitem{GoodmanKruskal1954}
L.~A.~Goodman and W.~H.~Kruskal,
\newblock Measures of association for cross classifications,
\newblock \emph{Journal of the American Statistical Association} \textbf{49} (1954), no.~268, 732--764.

\bibitem{Guimera2005}
R.~Guimer\`a, S.~Mossa, A.~Turtschi, and L.~A.~N.~Amaral,
\newblock The worldwide air transportation network: Anomalous centrality, community structure, and cities' global roles,
\newblock \emph{Proceedings of the National Academy of Sciences} \textbf{102} (2005), no.~22, 7794--7799.

\bibitem{Harary1969}
F.~Harary,
\newblock \emph{Graph Theory},
\newblock Addison-Wesley, Reading, MA (1969).

\bibitem{HararySchwenk1973}
F.~Harary and A.~J.~Schwenk,
\newblock The number of caterpillars,
\newblock \emph{Discrete Mathematics} \textbf{6} (1973), no.~4, 359--365.

\bibitem{Holme2002}
P.~Holme, B.~J.~Kim, C.~N.~Yoon, and S.~K.~Han,
\newblock Attack vulnerability of complex networks,
\newblock \emph{Physical Review E} \textbf{65} (2002), no.~5, 056109.

\bibitem{Jordan1869}
C.~Jordan,
\newblock Sur les assemblages de lignes,
\newblock \emph{Journal f\"ur die reine und angewandte Mathematik} \textbf{70} (1869), 185--190.

\bibitem{Kendall1938}
M.~G.~Kendall,
\newblock A new measure of rank correlation,
\newblock \emph{Biometrika} \textbf{30} (1938), no.~1--2, 81--93.

\bibitem{Kendall1945}
M.~G.~Kendall,
\newblock The treatment of ties in ranking problems,
\newblock \emph{Biometrika} \textbf{33} (1945), no.~3, 239--251.

\bibitem{Kendall1948}
M.~G.~Kendall,
\newblock \emph{Rank Correlation Methods},
\newblock Charles Griffin, London (1948).

\bibitem{Kitsak2010}
M.~Kitsak, L.~K.~Gallos, S.~Havlin, F.~Liljeros, L.~Muchnik, H.~E.~Stanley, and H.~A.~Makse,
\newblock Identification of influential spreaders in complex networks,
\newblock \emph{Nature Physics} \textbf{6} (2010), no.~11, 888--893.

\bibitem{MadarasParalic2026}
T.~Madaras and M.~Parali\v{c},
\newblock Betweenness centers of graphs,
\newblock \emph{arXiv preprint} arXiv:2609.09342 [math.CO] (2026).

\bibitem{McKayPiperno2014}
B.~D.~McKay and A.~Piperno,
\newblock Practical graph isomorphism, II,
\newblock \emph{Journal of Symbolic Computation} \textbf{60} (2014), 94--112.

\bibitem{Newman2005}
M.~E.~J.~Newman,
\newblock A measure of betweenness centrality based on random walks,
\newblock \emph{Social Networks} \textbf{27} (2005), no.~1, 39--54.

\bibitem{Newman2010}
M.~E.~J.~Newman,
\newblock \emph{Networks: An Introduction},
\newblock Oxford University Press, Oxford (2010).

\bibitem{Opsahl2010}
T.~Opsahl, F.~Agneessens, and J.~Skvoretz,
\newblock Node centrality in weighted networks: Generalizing degree and shortest paths,
\newblock \emph{Social Networks} \textbf{32} (2010), no.~3, 245--251.

\bibitem{Otter1948}
R.~Otter,
\newblock The number of trees,
\newblock \emph{Annals of Mathematics} \textbf{49} (1948), no.~3, 583--599.

\bibitem{ReadWilson1998}
R.~C.~Read and R.~J.~Wilson,
\newblock \emph{An Atlas of Graphs},
\newblock Oxford University Press, Oxford (1998).

\bibitem{Sabidussi1966}
G.~Sabidussi,
\newblock The centrality index of a graph,
\newblock \emph{Psychometrika} \textbf{31} (1966), no.~4, 581--603.

\bibitem{Schoch2016}
D.~Schoch and U.~Brandes,
\newblock Re-conceptualizing centrality in social networks,
\newblock \emph{European Journal of Applied Mathematics} \textbf{27} (2016), no.~6, 971--985.

\bibitem{Spearman1904}
C.~Spearman,
\newblock The proof and measurement of association between two things,
\newblock \emph{American Journal of Psychology} \textbf{15} (1904), no.~1, 72--101.

\bibitem{WassermanFaust1994}
S.~Wasserman and K.~Faust,
\newblock \emph{Social Network Analysis: Methods and Applications},
\newblock Cambridge University Press, Cambridge (1994).

\bibitem{WattsStrogatz1998}
D.~J.~Watts and S.~H.~Strogatz,
\newblock Collective dynamics of `small-world' networks,
\newblock \emph{Nature} \textbf{393} (1998), no.~6684, 440--442.

\bibitem{West2001}
D.~B.~West,
\newblock \emph{Introduction to Graph Theory}, 2nd edition,
\newblock Prentice Hall, Upper Saddle River, NJ (2001).

\bibitem{Wright1986}
R.~A.~Wright, B.~Richmond, A.~Odlyzko, and B.~D.~McKay,
\newblock Constant time generation of free trees,
\newblock \emph{SIAM Journal on Computing} \textbf{15} (1986), no.~2, 540--548.

\end{thebibliography}
\end{document}